\documentclass[11pt]{article}

\usepackage[T1]{fontenc}
\usepackage{lmodern}
\usepackage{amsmath,amssymb,amsthm,mathtools}
\usepackage{enumitem}
\usepackage[margin=1.08in]{geometry}
\usepackage{microtype}
\usepackage{xcolor}
\usepackage[hidelinks]{hyperref}

\setlist[enumerate]{leftmargin=2.4em,itemsep=0.2em,topsep=0.3em}
\setlist[itemize]{leftmargin=2.2em,itemsep=0.2em,topsep=0.3em}

\newtheorem{theorem}{Theorem}[section]
\newtheorem{lemma}[theorem]{Lemma}
\newtheorem{proposition}[theorem]{Proposition}
\newtheorem{corollary}[theorem]{Corollary}
\theoremstyle{definition}
\newtheorem{definition}[theorem]{Definition}

\newcommand{\Aut}{\operatorname{Aut}}
\newcommand{\Inn}{\operatorname{Inn}}
\newcommand{\cf}{\operatorname{cf}}
\newcommand{\leqsm}{\mathrel{\leq_{\mathrm{sm}}}}
\newcommand{\leqtr}{\mathrel{\leq_{\mathrm{tr}}}}

\title{Complete Existentially Closed Groups at Successor Cardinals}
\author{Mattia Brescia\thanks{Department of Mathematics, University of Naples Federico II, Italy. Email: \texttt{mattia.brescia@unina.it}. The author is a member of the non-profit association ``AGTA---Advances in Group Theory and Applications'' (\href{https://www.advgrouptheory.com}{\texttt{www.advgrouptheory.com}}) and is supported by GNSAGA (INdAM) and by the FRA project FORMALG of the University of Naples Federico II (CUP E65F22000060001).}}
\date{}
\hypersetup{pdftitle={Complete Existentially Closed Groups at Successor Cardinals},pdfauthor={Mattia Brescia}}

\begin{document}

\maketitle

\begin{abstract}
We prove in ZFC that for every uncountable regular cardinal $\kappa$ there is a complete existentially closed group of cardinality $\kappa^+$ all of whose abelian subgroups are countable; if $2^{\aleph_0}\leq\kappa^+$, it can be chosen to be $L_{\infty,\omega}$-equivalent to every $\kappa$-existentially closed group. We also prove that, for an uncountable cardinal $\kappa$ and a regular cardinal $\theta\geq\kappa$, there is a complete $\kappa$-existentially closed group of cardinality $\lambda=\theta^+$ if and only if $\lambda^{<\kappa}=\lambda$, and that its maximal abelian subgroups can then be required to have cardinality $\kappa$. This yields complete counterexamples to Question~20.40 of the Kourovka Notebook for every uncountable regular $\kappa$; independently, Corson and Shelah answered this question in the negative. The main tool is a construction of five elements of an overgroup whose images determine the restriction of an automorphism to the original group.
\end{abstract}



\section{Introduction}

A group $G$ is said to be existentially closed if every finite system of equations and inequations with coefficients in $G$ which has a solution in an overgroup of $G$ has a solution in $G$. More generally, if $\kappa$ is an infinite cardinal, $G$ is said to be $\kappa$-existentially closed if the same holds for systems of fewer than $\kappa$ equations and inequations in fewer than $\kappa$ variables. For the basic theory of these groups we refer to \cite{HigmanScott1988,KayaKegelKuzucuoglu2018,KegelKuzucuoglu2018,Macintyre1972}.

Shelah \cite{Shelah1977} proved that, given a countable existentially closed group $G^*$, there exists an existentially closed group $M$ of cardinality $\aleph_1$ which is complete (i.e., $Z(M)=1$ and $\Aut(M)=\Inn(M)$) and such that $M\equiv_{\infty,\omega}G^*$. Under the continuum hypothesis, every abelian subgroup of $M$ can also be required to be countable. The equivalence $M\equiv_{\infty,\omega}G^*$ means that $M$ and $G^*$ satisfy the same sentences of the infinitary language $L_{\infty,\omega}$, in which arbitrary conjunctions and disjunctions are allowed but quantification is finitary. As a consequence of Karp's theorem (\cite{Karp1965}), $M$ and $G^*$ have the same countable subgroups up to isomorphism. By a result of Macintyre \cite[Theorem~1]{Macintyre1972}, independently proved by Ed Fischer, two existentially closed groups are $L_{\infty,\omega}$-equivalent if and only if they have the same finitely generated subgroups up to isomorphism. We obtain the following result at successors of uncountable regular cardinals.

\begin{theorem}\label{thm:shelah-type}
Let $\kappa>\aleph_0$ be a regular cardinal. Then there exists a complete existentially closed group $M$ of cardinality $\kappa^+$ such that every abelian subgroup of $M$ is countable. If moreover $2^{\aleph_0}\leq\kappa^+$, then $M$ can be chosen to contain an isomorphic copy of every finitely generated group.
\end{theorem}

\begin{corollary}\label{cor:shelah-type}
Let $\kappa>\aleph_0$ be a regular cardinal such that $2^{\aleph_0}\leq\kappa^+$. Then there exists a complete existentially closed group $M$ of cardinality $\kappa^+$, all of whose abelian subgroups are countable, such that $M\equiv_{\infty,\omega}G$ for every existentially closed group $G$ containing a copy of every finitely generated group. In particular, $M\equiv_{\infty,\omega}G$ for every $\mu$-existentially closed group $G$ with $\mu>\aleph_0$.
\end{corollary}

\begin{proof}
Let $M$ be as in Theorem~\ref{thm:shelah-type}, containing a copy of every finitely generated group. If $G$ is existentially closed and contains a copy of every finitely generated group, then $M\equiv_{\infty,\omega}G$ by \cite[Theorem~1]{Macintyre1972}. Finally, a $\mu$-existentially closed group $G$ with $\mu>\aleph_0$ contains a copy of every countable group $C$, since the multiplication table of $C$ is a countable system of equations and inequations which is solvable in $G\times C$.
\end{proof}

This applies, for instance, when $\kappa^{<\kappa}=\kappa$. In this case $2^{\aleph_0}\leq\kappa$ and there exists a $\kappa$-existentially closed group of cardinality $\kappa$ (see for instance \cite{CorsonShelah2026,KayaKegelKuzucuoglu2018}), to which $M$ is $L_{\infty,\omega}$-equivalent.

In connection with the first theorem, Shelah and Ziegler \cite{ShelahZiegler1979} constructed, for every countable existentially closed group $G^*$ and every uncountable cardinal $\lambda$, $2^\lambda$ non-isomorphic existentially closed groups of cardinality $\lambda$ which are $L_{\infty,\omega}$-equivalent to $G^*$. Their Theorem~4 provides, for every uncountable cardinal, such a group in which every subgroup of uncountable regular cardinality contains a free subgroup of the same cardinality; in particular, all its abelian subgroups are countable. Giorgetta and Shelah \cite{GiorgettaShelah1984} obtained, for every countable existentially closed group $G^*$, an existentially closed group of cardinality $2^{\aleph_0}$ which is $L_{\infty,\omega}$-equivalent to $G^*$ and in which every abelian subgroup is countable. See also Macintyre \cite{Macintyre1976} for earlier constructions using Jensen's principle $\diamondsuit$. Thus each of the two properties in Theorem~\ref{thm:shelah-type} can be obtained in ZFC: completeness in cardinality $\aleph_1$ by \cite{Shelah1977}, and the countability of all abelian subgroups in every uncountable cardinality by \cite[Theorem~4]{ShelahZiegler1979}. The point of Theorem~\ref{thm:shelah-type} is that both properties are obtained simultaneously at successors of uncountable regular cardinals, without assuming CH. For further results on automorphisms and centralizers in $\kappa$-existentially closed groups see \cite{BresciaErsoyKuzucuoglu2025,BresciaErsoyKuzucuoglu2027,Hickin1985,KayaKuzucuoglu2022}.

In \cite{KayaEtAl2025}, Kaya, Kuzucuo\u{g}lu, Longobardi and Maj proved that if $\kappa$ is regular and $G$ is a $\kappa$-existentially closed group of cardinality $\kappa$, then $|\Aut(G)|=2^\kappa$. Kaya and Kuzucuo\u{g}lu ask in Question~20.40 of the Kourovka Notebook \cite{Kourovka2026} whether $|\Aut(G)|=2^\lambda$ for every $\kappa$-existentially closed group $G$ of cardinality $\lambda>\kappa$, where $\kappa$ is regular. Our second result characterizes the existence of complete $\kappa$-existentially closed groups at successors of regular cardinals $\theta\geq\kappa$.

\begin{theorem}\label{thm:kappa-ec-complete}
Let $\kappa>\aleph_0$ be a cardinal and let $\theta\geq\kappa$ be a regular cardinal. Put $\lambda=\theta^+$. Then there exists a complete $\kappa$-existentially closed group $N$ of cardinality $\lambda$ if and only if $\lambda^{<\kappa}=\lambda$. In this case, $N$ can be chosen so that every maximal abelian subgroup of $N$ has cardinality $\kappa$.
\end{theorem}

Independently, Corson and Shelah \cite{CorsonShelah2026} proved in ZFC that for every uncountable regular cardinal $\kappa$ and every cardinal $\mu>\kappa$ there exists a $\kappa$-existentially closed group of cardinality $2^\mu$ with exactly $2^\mu$ automorphisms, answering Question~20.40 in the negative. Theorem~\ref{thm:kappa-ec-complete} gives complete groups at successors of regular cardinals, including $\kappa^+$ whenever $\kappa$ is regular and $(\kappa^+)^{<\kappa}=\kappa^+$, while completeness determines the entire automorphism group, not just its cardinality. The condition $\lambda^{<\kappa}=\lambda$ is necessary even without completeness (see \cite[Theorem~14]{CorsonShelah2026}, of which Proposition~\ref{prop:necessity} below gives a short direct proof).

For every uncountable cardinal $\kappa$, the cardinal $\rho=2^\kappa$ satisfies $\rho^{<\kappa}=\rho$. If $\kappa$ is regular, it is well known that the smaller cardinal $\rho=2^{<\kappa}$ also satisfies $\rho^{<\kappa}=\rho$. Whenever $\sigma\geq\kappa$ and $\sigma^{<\kappa}=\sigma$, every sequence of length less than $\kappa$ in $\sigma^+$ is bounded, giving $(\sigma^+)^{<\kappa}=\sigma^+$. Moreover, if $\kappa$ is regular and $\kappa^{<\kappa}=\kappa$, then $2^{<\kappa}=\kappa$. Applying Theorem~\ref{thm:kappa-ec-complete} with $\theta=\rho^+$, or with $\theta=\rho$ when $\rho$ is regular, we obtain the following.

\begin{corollary}\label{cor:zfc-existence}
Let $\kappa$ be an uncountable cardinal. Then there is a complete $\kappa$-existentially closed group of cardinality $(2^\kappa)^{++}$, and of cardinality $(2^\kappa)^+$ if $2^\kappa$ is regular. If $\kappa$ is regular, there is such a group of cardinality $(2^{<\kappa})^{++}$, and of cardinality $(2^{<\kappa})^+$ if $2^{<\kappa}$ is regular. In particular, if $\kappa^{<\kappa}=\kappa$, there is a complete $\kappa$-existentially closed group of cardinality $\kappa^+$. Consequently, for every uncountable regular $\kappa$, Question~20.40 has a negative answer even within complete groups.
\end{corollary}

By \cite[Proposition~3]{KayaKegelKuzucuoglu2018}, every $\kappa$-existentially closed group has cardinality at least $2^{<\kappa}$. If $\kappa$ is singular, this bound can be improved: write $\kappa=\sum_{i<\cf(\kappa)}\kappa_i$ with $\kappa_i<\kappa$, and let $\lambda$ be the cardinality of a $\kappa$-existentially closed group. Then Proposition~\ref{prop:necessity} gives $\lambda^\kappa=\prod_{i<\cf(\kappa)}\lambda^{\kappa_i}=\lambda^{\cf(\kappa)}=\lambda$, and hence $\lambda\geq 2^\kappa$. Thus the corollary is optimal in the sense it gives a cardinality within two cardinal successors of the lower bound, namely $2^{<\kappa}$ if $\kappa$ is regular and $2^\kappa$ if $\kappa$ is singular.

The smallest instance of Theorem~\ref{thm:kappa-ec-complete} is already of interest. An $\aleph_1$-existentially closed group has cardinality at least $2^{\aleph_0}\geq\aleph_1$, and one of cardinality $\aleph_1$, which exists exactly under CH, has $2^{\aleph_1}$ automorphisms by \cite{KayaEtAl2025}, so it is not complete. Hence a complete $\aleph_1$-existentially closed group has cardinality at least $\aleph_2$. By \cite[Corollary~15]{CorsonShelah2026}, an $\aleph_1$-existentially closed group of cardinality $\aleph_2$ exists if and only if $2^{\aleph_0}\leq\aleph_2$. The following corollary shows that the same condition characterizes the existence of a complete one; in particular, if $2^{\aleph_0}=\aleph_2$, there are complete $\aleph_1$-existentially closed groups of cardinality $\aleph_2$, although there is no $\aleph_1$-existentially closed group of cardinality $\aleph_1$.

\begin{corollary}\label{cor:aleph-two}
There is a complete $\aleph_1$-existentially closed group of cardinality $\aleph_2$ if and only if $2^{\aleph_0}\leq\aleph_2$.
\end{corollary}

\begin{proof}
Apply Theorem~\ref{thm:kappa-ec-complete} with $\kappa=\theta=\aleph_1$, noting that $\aleph_2^{<\aleph_1}=\aleph_2^{\aleph_0}=\max(\aleph_2,2^{\aleph_0})$.
\end{proof}

For $\kappa=\aleph_0$, the existence of a complete $\kappa$-existentially closed group of cardinality $\theta^+$, for every uncountable regular $\theta$, follows already from Theorem~\ref{thm:shelah-type}.

The idea behind the proofs of both theorems is the following. Given a non-inner automorphism $f$ of a group $H$, we look for a free subgroup $A$ of $H$ and an extension in which a new element centralizes $A$ but the centralizer of $f(A)$ is contained in $H$. To this end we use amalgamated products and the theory of groups acting on trees. For the use of centralizers in similar transfinite constructions, see \cite[Proposition~2]{HickinMacintyre1980} and \cite[Proposition~2.2]{BresciaErsoyKuzucuoglu2025}. Transfinite constructions of complete groups, in which non-inner automorphisms are eliminated along a chain, also appear in the theory of locally finite groups; see, for instance, \cite{Hickin1978,ShelahLF,Thomas1986}. We also show how to adjoin five elements to $H$ in such a way that an automorphism of any further overgroup which leaves $H$ invariant is determined on $H$ by its action on those five elements. Hence it suffices to deal with five-tuples of elements rather than with all automorphisms of $H$ and no assumption such as $2^{|H|}=|H|^+$ is needed. A related tool appears in \cite[Claim~12]{CorsonShelah2026}, where automorphisms of a group of cardinality $2^\mu$ are determined by their values on $\mu$ elements with prescribed centralizers; here five elements suffice, at the price of determining only the restriction of an automorphism to an intermediate group which it leaves invariant.

Section~2 recalls the main definitions. Section~3 establishes preservation results for amalgamated products, Section~4 constructs the extensions used to control automorphisms, and Section~5 gives a criterion for completeness. The two constructions are carried out in Sections~6 and~7. All the numbered results of the paper have also been formalized in Lean~4 and verified by its kernel; the code is available in \cite{BresciaLean}.

\section{Preliminaries}

Our notation is mostly standard. In particular, for $A\leq G$ and $g\in G$ we write $A^g=g^{-1}Ag$ and $[x,y]=x^{-1}y^{-1}xy$. For elements we use the same convention $x^g=g^{-1}xg$. We denote by $F_\kappa$ the free group of rank $\kappa$ and by $F(X)$ the free group freely generated by a set $X$, writing $F(x_1,\ldots,x_n)$ when $X=\{x_1,\ldots,x_n\}$. We refer to \cite{LyndonSchupp1977} for normal forms in amalgamated products and HNN extensions, and to \cite{Serre1980} for the theory of groups acting on trees.

\begin{definition}
Let $\kappa$ be an infinite cardinal. A group $G$ is \emph{$\kappa$-existentially closed} if every system of fewer than $\kappa$ equations and inequations, in fewer than $\kappa$ variables and with coefficients in $G$, which is solvable in an overgroup of $G$, is solvable in $G$. The usual notion of an existentially closed group is the corresponding finitary condition.
\end{definition}

Of course, every $\kappa$-existentially closed group is existentially closed. Recall also that every existentially closed group has trivial center.

Our first result is due to Corson and Shelah (see \cite[Theorem~14]{CorsonShelah2026}). Since we have a short and direct proof of it, we give it here.

\begin{proposition}\label{prop:necessity}
Let $\kappa$ be an infinite cardinal and let $G$ be a $\kappa$-existentially closed group of infinite cardinality $\lambda$. Then $\lambda^{<\kappa}=\lambda$.
\end{proposition}
\begin{proof}
If $\lambda<\kappa$, the system $\{x\neq g:g\in G\}$ is solvable in $G\times\mathbb Z$ but not in $G$, a contradiction. Thus $\lambda\geq\kappa$. Let $\mu<\kappa$ be an infinite cardinal. By \cite[Proposition~3]{KayaKegelKuzucuoglu2018}, we have $2^\mu\leq\lambda$. If $A,B\leq G$ have cardinality less than $\kappa$ and $\sigma\colon A\to B$ is an isomorphism, the system $\{x^{-1}ax=\sigma(a):a\in A\}$ is solvable in the HNN extension of $G$ associated with $\sigma$. It consists of fewer than $\kappa$ equations, hence is solvable in $G$. Thus $\sigma$ is induced by conjugation in $G$.

If $\varphi,\psi\colon F_\mu\to G$ have the same kernel, then $\varphi(w)\mapsto\psi(w)$ defines an isomorphism between subgroups of cardinality at most $\mu<\kappa$, so there exists $g\in G$ such that $\psi(w)=g^{-1}\varphi(w)g$ for all $w\in F_\mu$. Since $F_\mu$ has at most $2^\mu$ normal subgroups, we obtain $\lambda^\mu=|\operatorname{Hom}(F_\mu,G)|\leq 2^\mu\cdot\lambda=\lambda$. As $\lambda^n=\lambda$ for every positive finite $n$, it follows that $\lambda^{<\kappa}=\lambda$.
\end{proof}

We now recall Shelah's notion of smallness.

\begin{definition}\label{def:small}
A subset $X$ of a group $G$ is \emph{small in $G$} if it is contained in a finitely generated subgroup of $G$.
\end{definition}

\begin{definition}\label{def:relations}
For $G\leq H$, write $G\leqsm H$ if every subset of $G$ which is small in $H$ is already small in $G$.
\end{definition}
The relation $\leqsm$ is transitive. If $G\leqsm H_i$ for every member of an increasing chain $(H_i)$, then $G\leqsm\bigcup_i H_i$, since every finitely generated subgroup of the union is contained in some $H_i$. Moreover, if $G$ is a retract of $H$, then $G\leqsm H$, since a retraction maps each finitely generated subgroup of $H$ to a finitely generated subgroup of $G$.

\begin{definition}
For $B\leq H$, write $B\leqtr H$ if every $x\in H$ such that $B^x\leq B$ belongs to $B$.
\end{definition}
Clearly, if $B\leqtr H$, then $N_H(B)=B$ and $C_H(B)=Z(B)$.

Finally, we recall some facts from Bass--Serre theory \cite{Serre1980}. The amalgamated free product $P=G*_K L$ acts without inversions on its associated tree, the vertex stabilizers being the conjugates of $G$ and $L$, and the edge stabilizers being the conjugates of $K$. An element acting without inversions on a tree is called \emph{elliptic} if it fixes a vertex and \emph{hyperbolic} otherwise. A hyperbolic element acts as a non-trivial translation on a unique bi-infinite geodesic of the tree, called its \emph{axis}. We shall say that two rays represent the same end if they have a common tail. Let $D$ be an abelian group acting without inversions on a tree. Then either $D$ fixes a vertex, or $D$ contains a hyperbolic element (in which case $D$ preserves its axis), or every element of $D$ is elliptic but $D$ fixes no vertex. In the last case, every finitely generated subgroup of $D$ fixes a vertex, so $D$ fixes an end and, if $(v_n)_{n<\omega}$ is a ray representing this end, every element of $D$ fixes pointwise a tail of the ray, so that $D=\bigcup_{n<\omega}\operatorname{Stab}_D(v_n)$ (see \cite[Chapter~I, Section~6.4, Propositions~24--25, and Section~6.5, Exercise~2]{Serre1980}). These facts will be used without further reference throughout the paper.

\section{Preservation under amalgamated products}

We begin with two elementary consequences of the action on the Bass--Serre tree.

\begin{lemma}\label{lem:first-edge}
Let $K\leq G,L$, put $P=G*_K L$, and let $X\subseteq G$. If $x\in P\setminus G$ and $x^{-1}Xx\subseteq G$, then $X\subseteq g^{-1}Kg$ for some $g\in G$.
\end{lemma}

\begin{proof}
Let $T$ be the Bass--Serre tree and let $v$ be the vertex stabilized by $G$. Every element of $X$ fixes both $v$ and $xv$. Since $x\notin G$, the segment $[v,xv]$ is non-trivial, and its first edge has stabilizer $g^{-1}Kg$ for some $g\in G$. Hence $X\subseteq g^{-1}Kg$.
\end{proof}

\begin{lemma}\label{lem:abelian-amalgam}
Let $\tau$ be an infinite cardinal, let $K\leq G,L$ and put $P=G*_K L$. If every abelian subgroup of $G$ and of $L$ has cardinality at most $\tau$, then every abelian subgroup of $P$ has cardinality at most $\tau$.
\end{lemma}
\begin{proof}
Let $D\leq P$ be abelian and let $T$ be the Bass--Serre tree. If $D$ fixes a vertex, it is conjugate into $G$ or $L$ and has cardinality at most $\tau$. If $D$ contains a hyperbolic element, it preserves its axis. The image of $D$ is a subgroup of the group of the isometries of the axis, i.e. an infinite dihedral group, and is therefore countable, while the kernel is contained in an edge stabilizer and is therefore an abelian subgroup of a conjugate of $K$, of cardinality at most $\tau$. Thus $|D|\leq\tau$. Finally, if every element of $D$ is elliptic but $D$ has no common fixed vertex, then $D$ fixes an end. Along a ray representing that end, $D$ is the union of countably many abelian subgroups of vertex stabilizers, each of cardinality at most $\tau$. Again $|D|\leq\tau$.
\end{proof}

\begin{proposition}\label{prop:finite-amalgam}
Let $K\leq G,L$, where $K$ and $L$ are finitely generated, and put $P=G*_K L$. Then the following hold.
\begin{enumerate}[label=\textup{(\roman*)}]
\item $G\leqsm P$.
\item If $B\leq G$ is uncountable, $x\in P$ and $B^x\leq G$, then $x\in G$.
\item If $C\subseteq G$ is non-small in $G$, then $C_P(C)\subseteq G$.
\item If every abelian subgroup of $G$ is countable, then every abelian subgroup of $P$ is countable.
\end{enumerate}
\end{proposition}

\begin{proof}
For (i), let $X$ be a subset of $G$ which is small in $P$. Then there exists a finite subset $Y$ of $G$ such that $X\subseteq\langle Y,L\rangle$. Let $G_0=\langle Y,K\rangle$. By the normal form theorem, $\langle G_0,L\rangle\simeq G_0*_K L$ via the natural embeddings, and $\langle G_0,L\rangle\cap G=G_0$. Hence $X\subseteq G_0$, and, since $K$ is finitely generated, $X$ is small in $G$. If (ii) failed for some $x\notin G$, Lemma~\ref{lem:first-edge} would place $B$ in a conjugate of the finitely generated group $K$, which is countable, and this is impossible. Similarly, if $x\notin G$ centralized the set $C$ in (iii), the same lemma would put $C$ in a conjugate of $K$, making $C$ small in $G$. Finally, (iv) follows from Lemma~\ref{lem:abelian-amalgam}, since $L$ is countable.
\end{proof}

\begin{proposition}\label{prop:small-amalgam}
Let $K\leq G,L$ and put $P=G*_K L$. If $B\leq G$ has cardinality greater than $|K|$, every $x\in P$ such that $B^x\leq G$ belongs to $G$. In particular:
\begin{enumerate}[label=\textup{(\roman*)}]
\item if $B\leq G$ has cardinality greater than $|K|$ and $B\leqtr G$, then $B\leqtr P$;
\item if $C\leq G$ has cardinality greater than $|K|$ and $C_G(C)\subseteq R\leq G$, then $C_P(C)\subseteq R$.
\end{enumerate}
\end{proposition}

\begin{proof}
If $x\notin G$ and $x^{-1}Bx\subseteq G$, Lemma~\ref{lem:first-edge} gives $B\subseteq g^{-1}Kg$ for some $g\in G$, contrary to $|B|>|K|$. The two consequences are immediate.
\end{proof}

Let $A\leq G$ and let $\langle z\rangle$ be an infinite cyclic group. We call
$$
G*_A(A\times\langle z\rangle)
=
\langle G,z\mid [z,a]=1\text{ for all }a\in A\rangle
$$
a \emph{centralizer extension of $G$ over $A$}.

\begin{proposition}\label{prop:centralizer-extension}
Let $A\leq G$ be a free group and put $P=G*_A(A\times\langle z\rangle)$. Then the following hold.
\begin{enumerate}[label=\textup{(\roman*)}]
\item $G\leqsm P$.
\item If $B\leq G$ and $B\nleq g^{-1}Ag$ for every $g\in G$, then every $x\in P$ such that $B^x\leq G$ belongs to $G$.
\item If $C\subseteq G$ is abelian and non-small in $G$, then $C_P(C)\subseteq G$.
\item If every abelian subgroup of $G$ is countable, then every abelian subgroup of $P$ is countable.
\end{enumerate}
\end{proposition}

\begin{proof}
The homomorphism which is the identity on $G$ and sends $z$ to $1$ is a retraction $P\to G$, so $G\leqsm P$. Statement (ii) follows directly from Lemma~\ref{lem:first-edge}.

If $x\in P\setminus G$ centralizes the abelian non-small set $C$, Lemma~\ref{lem:first-edge} gives $C\subseteq g^{-1}Ag$ for some $g\in G$. Every abelian subgroup of a free group is cyclic, so $C$ would be small in $G$, proving (iii).

Finally, every abelian subgroup of $A\times\langle z\rangle$ is countable, thus (iv) follows from Lemma~\ref{lem:abelian-amalgam}.
\end{proof}

We now use these results to construct existentially closed extensions preserving the countability of abelian subgroups and certain conditions on transporters and centralizers. To this end, we first consider unions of chains of groups.

Recall that an increasing chain of groups is said to be \emph{continuous} if at every limit ordinal the corresponding group is the union of all preceding groups.

The following argument is adapted from the proof of the main theorem in \cite{Shelah1977}.

\begin{lemma}\label{lem:limit-abelian}
Let $\delta$ be a limit ordinal and let $(G_\alpha)_{\alpha<\delta}$ be a continuous increasing chain. Assume that the following hold:
\begin{enumerate}[label=\textup{(\roman*)}]
\item every abelian subgroup of every $G_\alpha$ is countable;
\item if $C\subseteq G_\alpha$ is abelian and non-small in $G_\alpha$, then $C_{G_\beta}(C)\subseteq G_\alpha$ for every $\beta$ with $\alpha<\beta<\delta$.
\end{enumerate}
Then every abelian subgroup of $G_\delta=\bigcup_{\alpha<\delta}G_\alpha$ is countable.
\end{lemma}

\begin{proof}
For a contradiction, suppose $D$ is an uncountable abelian subgroup of $G_\delta$. By (i), $D$ is not contained in $G_\alpha$ for any $\alpha<\delta$.

If $\cf(\delta)=\omega$, choose an increasing cofinal sequence $(\delta_n)_{n<\omega}$. Then $D=\bigcup_{n<\omega}(D\cap G_{\delta_n})$, so one of the intersections is uncountable, a contradiction. Hence $\cf(\delta)>\omega$.

Choose now ordinals $\alpha_0<\alpha_1<\cdots<\delta$ and elements $d_n\in D$ such that $d_n\in G_{\alpha_{n+1}}\setminus G_{\alpha_n}$ for every $n<\omega$. Put $\beta=\sup_{n<\omega}\alpha_n<\delta$ and $C=\{d_n:n<\omega\}\subseteq G_\beta$. If $C$ were contained in a finitely generated subgroup $Q\leq G_\beta$, then $Q\leq G_\gamma$ for some $\gamma<\beta$, but $d_n\notin G_{\alpha_n}$ for all sufficiently large $n$ with $\gamma<\alpha_n$, a contradiction. Hence $C$ is non-small in $G_\beta$, and (ii) gives $C_{G_\delta}(C)\subseteq G_\beta$. Since $D$ is abelian and contains $C$, this implies $D\subseteq G_\beta$, a contradiction.
\end{proof}

\begin{lemma}\label{lem:ec-extension}
Let $\chi>\aleph_0$ and let $G$ be a group of cardinality $\chi$ whose abelian subgroups are countable. Let $(H_i)_{i\in I}$ and $(B_j)_{j\in J}$ be families of subgroups of $G$ such that $|H_i|=|B_j|=\chi$. Assume $H_i\leqtr G$ for every $i\in I$, and for every $j\in J$ fix $R_j\leq G$ with $C_G(B_j)\subseteq R_j$. Then there is an existentially closed group $E\geq G$ of cardinality $\chi$, with $|E\setminus G|=\chi$, such that
\begin{enumerate}[label=\textup{(\roman*)}]
\item $G\leqsm E$;
\item $H_i\leqtr E$ for every $i\in I$;
\item $C_E(B_j)\subseteq R_j$ for every $j\in J$;
\item every abelian subgroup of $E$ is countable;
\item if $C\subseteq G$ is abelian and non-small in $G$, then $C_E(C)=C_G(C)$.
\end{enumerate}
Moreover, $E$ contains a subgroup of the form $G*F$, where $F$ is a free group of rank $\chi$.
\end{lemma}

\begin{proof}
Let $F$ be a free group of rank $\chi$ and put $E_0=G*F$. Clearly $|E_0|=|E_0\setminus G|=\chi$. Since $G$ is a retract of $E_0$, we have $G\leqsm E_0$. By Proposition~\ref{prop:small-amalgam}, we have $H_i\leqtr E_0$ and $C_{E_0}(B_j)=C_G(B_j)\subseteq R_j$ for all $i\in I$ and $j\in J$. Moreover, by Lemma~\ref{lem:first-edge}, $C_{E_0}(C)=C_G(C)$ for every non-small subset $C$ of $G$. Since every abelian subgroup of $F$ is cyclic, Lemma~\ref{lem:abelian-amalgam} ensures that every abelian subgroup of $E_0$ is countable.

Let now $P$ be an overgroup of $G$ of cardinality $\chi$ satisfying \textup{(i)}--\textup{(v)} with $P$ in place of $E$. We shall construct an overgroup $Q$ of $P$ of cardinality $\chi$ satisfying the same conditions and containing a solution of every finite system of equations and inequations with coefficients in $P$ which is solvable in an overgroup of $P$.

Enumerate all such systems as $(\Sigma_\xi(\bar x_\xi,\bar a_\xi))_{\xi<\chi}$, where $\bar x_\xi$ is a finite tuple of variables and $\bar a_\xi$ is a finite tuple of elements of $P$, and put $Q_0=P$. Suppose that $Q_\xi$ has been constructed. Choose a solution $\bar b_\xi$ of $\Sigma_\xi$ in an overgroup of $P$ and put $K_\xi=\langle\bar a_\xi\rangle$ and $L_\xi=\langle K_\xi,\bar b_\xi\rangle$. Then both $K_\xi$ and $L_\xi$ are finitely generated. Since $K_\xi\leq P\leq Q_\xi$ and $K_\xi\leq L_\xi$, the group $Q_{\xi+1}=Q_\xi*_{K_\xi}L_\xi$ contains a solution of $\Sigma_\xi$. At limit ordinals we take unions.

By Proposition~\ref{prop:finite-amalgam}(i) and induction, we have $Q_\eta\leqsm Q_\zeta$ whenever $\eta<\zeta\leq\chi$. Thus, if $C$ is a non-small subset of $Q_\eta$, then $C$ remains non-small in every subsequent group of the chain. It follows from Proposition~\ref{prop:finite-amalgam}(iii), by induction, that $C_{Q_\zeta}(C)=C_{Q_\eta}(C)$ for every $\zeta$ with $\eta<\zeta\leq\chi$. Since each $H_i$ is uncountable, Proposition~\ref{prop:finite-amalgam}(ii) gives, by induction, $H_i\leqtr Q_\xi$ for every $i\in I$ and $\xi\leq\chi$. Similarly, each $B_j$ is uncountable and hence non-small, so that Proposition~\ref{prop:finite-amalgam}(iii) gives $C_{Q_\xi}(B_j)=C_P(B_j)\subseteq R_j$ for every $j\in J$ and $\xi\leq\chi$. Finally, every abelian subgroup of $Q_\xi$ is countable, by Proposition~\ref{prop:finite-amalgam}(iv) at successor stages and Lemma~\ref{lem:limit-abelian} at limit stages. It follows that $Q=Q_\chi$, which has cardinality $\chi$, satisfies \textup{(i)}--\textup{(v)} with $Q$ in place of $E$.

Starting with $E_0$, construct recursively $E_{n+1}$ from $E_n$ in the same way as $Q$ was constructed from $P$, and put $E=\bigcup_{n<\omega}E_n$. Every finite system with coefficients in $E$ has its coefficients in some $E_n$ and, if solvable in an overgroup of $E$, has a solution in $E_{n+1}$. Thus $E$ is existentially closed. Conditions \textup{(i)}--\textup{(iii)} and \textup{(v)} follow by taking unions. Moreover, if $D$ is an abelian subgroup of $E$, then $D=\bigcup_{n<\omega}(D\cap E_n)$ is countable. Finally, as $E_0\leq E$ and $|E|=\chi$, we have $|E\setminus G|=\chi$, as required.
\end{proof}

\section{Separating non-inner automorphisms}\label{sec:sep}

We now construct extensions of groups which prevent certain non-inner automorphisms of their subgroups from extending to automorphisms of the resulting groups.

\begin{definition}\label{def:FR}
A group $H$ of cardinality $\chi$ has the \emph{$\chi$-free extension property} if, for every $X\subseteq H$ with $|X|<\chi$, there are $\chi$ elements $c\in H$ of infinite order such that $\langle X,c\rangle=\langle X\rangle*\langle c\rangle$. We shall say that such an element $c$ is \emph{free over} $\langle X\rangle$.
\end{definition}

Observe that if $H$ has the $\chi$-free extension property and $K\leq H$ has cardinality less than $\chi$, then the elements free over $K$ generate $H$, since, for every element $h\in H$, one can choose $c$ free over $\langle K,h\rangle$, so both $hc$ and $c^{-1}$ are free over $K$.

\begin{lemma}\label{lem:pair-normal-form}
Let $A$ be a group and let $G=A*F(c,d)$, where $c,d$ freely generate $F(c,d)$. Suppose that $u\in (A*\langle c\rangle)\setminus A$ and $v\in (A*\langle d\rangle)\setminus A$ satisfy $uv\in A*\langle cd\rangle$ and $vu\in A*\langle dc\rangle$. Then there exist $p,q\in A$ such that $u=pcq$ and $v=q^{-1}dp^{-1}$.
\end{lemma}

\begin{proof}
Consider reduced expressions in the free product $G=A*F(c,d)$. Any non-zero power of $c$ occurring in the reduced expression for $u$, except possibly the last, remains a factor in the reduced expression for $uv$. Since the factors from $F(c,d)$ in the reduced expression for an element of $A*\langle cd\rangle$ are non-zero powers of $cd$, the reduced expression for $u$ can contain only one power of $c$. Applying the same argument to $vu$, we may write $u=pc^m q$ and $v=rd^n s$ with $p,q,r,s\in A$ and $m,n\neq0$. The condition $uv\in A*\langle cd\rangle$ gives $qr=1$ and $c^m d^n\in\langle cd\rangle$, so $m=n=1$. Similarly, $vu\in A*\langle dc\rangle$ gives $sp=1$. Hence $u=pcq$ and $v=q^{-1}dp^{-1}$.
\end{proof}

The following lemma is motivated by the argument in \cite[Section~11]{Shelah1977}. A related statement for algebraically closed groups is \cite[Lemma~2.2]{Hickin1985}.

\begin{lemma}\label{lem:generic-escape}
Let $\chi>\aleph_0$ and let $H\leq G$ be such that $H\leqtr G$ and $H$ has the $\chi$-free extension property. Let $f\in\Aut(H)$ be non-inner, let $A\leq K\leq H$ with $|K|<\chi$, and let $g\in G$. Then there is an element $c\in H$ of infinite order such that $\langle K,c\rangle=K*\langle c\rangle$ and $g^{-1}f(c)g\notin A*\langle c\rangle$.
\end{lemma}

\begin{proof}
Suppose otherwise. Thus
\begin{equation}\label{eq:escape-assumption}
g^{-1}f(x)g\in A*\langle x\rangle
\end{equation}
for every $x$ free over $K$. Since the elements free over $K$ generate $H$, it follows from \eqref{eq:escape-assumption} that $g^{-1}f(H)g\leq H$. As $f(H)=H$ and $H\leqtr G$, we have $g\in H$.

Define now $\varphi\in\Aut(H)$ by $\varphi(h)=g^{-1}f(h)g$ for all $h\in H$. It is non-inner and satisfies
\begin{equation}\label{eq:phi-cyclic}
\varphi(x)\in A*\langle x\rangle
\end{equation}
for every $x$ free over $K$.

Choose $c$ free over $K$ with $\varphi(c)\notin A$, which is possible since $|A|<\chi$. Fix $h\in H$ and put $D=\langle K,h,c\rangle$. Choose $d$ free over $D$ such that $\varphi(d),\varphi(hd)\notin A$, which is possible since each of these two restrictions excludes fewer than $\chi$ choices. We have $\langle K,c,d\rangle=K*F(c,d)$ and  $\langle K,c,hd\rangle=K*F(c,hd)$. In particular, $cd,dc,c(hd),(hd)c$ are free over $K$. By \eqref{eq:phi-cyclic} and Lemma~\ref{lem:pair-normal-form} applied to $(c,d)$, we have $\varphi(c)=pcq$ and $\varphi(d)=q^{-1}dp^{-1}$ for some $p,q\in A$. The elements $p,q$ are uniquely determined by the reduced expression for $\varphi(c)$ and hence do not depend on $h$ or $d$. Applying the same lemma to $(c,hd)$ gives $\varphi(hd)=q^{-1}(hd)p^{-1}$. Consequently $\varphi(h)=\varphi(hd)\varphi(d)^{-1}=q^{-1}hq$. Since $h$ was arbitrary, $\varphi$ is inner, a contradiction.
\end{proof}

The argument used below to control centralizers is related to that of Hickin and Macintyre \cite[Lemma~4]{HickinMacintyre1980}; see also \cite[Lemma~2.1]{BresciaErsoyKuzucuoglu2025}.

\begin{lemma}\label{lem:separation}
Let $\chi>\aleph_0$ and let $H\leq G$ be groups of cardinality $\chi$. Assume $H\leqtr G$ and $H$ has the $\chi$-free extension property. Let $f\in\Aut(H)$ be non-inner, and let $(B_\nu)_{\nu<\mu}$ be a family of subgroups of $G$, each of cardinality $\chi$, where $\mu\leq\chi$. Then there is a subgroup $A\leq H$ with $A\simeq F_\chi$ such that
\begin{enumerate}[label=\textup{(\roman*)}]
\item $C_G(f(A))\subseteq H$,
\item $g^{-1}f(A)g\nleq A$ for every $g\in G$,
\item $g^{-1}B_\nu g\nleq A$ for every $\nu<\mu$ and $g\in G$.
\end{enumerate}
\end{lemma}

\begin{proof}
Enumerate the following three types of requirements (regarded as distinct even when they involve the same element) in a sequence of length $\chi$:
\begin{enumerate}[label=\textup{(\alph*)}]
\item all elements of $G\setminus H$;
\item all elements of $G$;
\item all pairs $(\nu,g)\in\mu\times G$.
\end{enumerate}
Starting with $A_0=1$ and $D_0=\varnothing$, construct a continuous increasing chain of free subgroups $A_\xi\leq H$ and an increasing chain of sets $D_\xi\subseteq H\setminus\{1\}$, for $\xi<\chi$, with $|A_\xi|,|D_\xi|<\chi$ and $D_\xi\cap A_\xi=\varnothing$. Put $K_\xi=\langle A_\xi\cup D_\xi\rangle$. Since $\chi$ is uncountable, $|K_\xi|<\chi$.

Suppose that $A_\xi$ and $D_\xi$ have been constructed. Whenever a new generator $c$ is adjoined, we choose it free over $K_\xi$ and put $A_{\xi+1}=A_\xi*\langle c\rangle$. Normal forms in $K_\xi*\langle c\rangle$ give
\begin{equation}\label{eq:avoidance}
(A_\xi*\langle c\rangle)\cap K_\xi=A_\xi,
\end{equation}
so every element already in $D_\xi$ remains outside the free group $A_{\xi+1}$. We define $A_{\xi+1}$ and $D_{\xi+1}$ according to the type of the $\xi$-th term of the sequence.

If the term is an element $x\in G\setminus H$ of type \textup{(a)}, then $x$ does not centralize $H$, since $H\leqtr G$. As the elements free over $K_\xi$ generate $H$, we may choose an element $c$ free over $K_\xi$ such that $[x,f(c)]\neq1$. Put $A_{\xi+1}=A_\xi*\langle c\rangle$ and $D_{\xi+1}=D_\xi$.

If the term is an element $g\in G$ of type \textup{(b)}, apply Lemma~\ref{lem:generic-escape} with $A=A_\xi$ and $K=K_\xi$ to choose an element $c$ free over $K_\xi$ such that $y=g^{-1}f(c)g\notin A_\xi*\langle c\rangle$. Put $A_{\xi+1}=A_\xi*\langle c\rangle$ and $D_{\xi+1}=D_\xi\cup(\{y\}\cap H)$.

If the term is a pair $(\nu,g)$ of type \textup{(c)}, choose an element $b\in B_\nu$ such that $g^{-1}bg\notin A_\xi$, which is possible since $|B_\nu|=\chi>|A_\xi|$. Put $A_{\xi+1}=A_\xi$ and $D_{\xi+1}=D_\xi\cup(\{g^{-1}bg\}\cap H)$.

At limit ordinals take unions. Since each stage adds at most one generator to $A_\xi$ and at most one element to $D_\xi$, we have $|A_\xi|\leq\max(|\xi|,\aleph_0)<\chi$ and $|D_\xi|\leq|\xi|<\chi$ for every $\xi<\chi$. By \eqref{eq:avoidance} and the choice of the new members of $D_{\xi+1}$, we have $D_\xi\cap A_\xi=\varnothing$ for every $\xi<\chi$. Hence every element of $\bigcup_{\xi<\chi}D_\xi$ lies outside $A=\bigcup_{\xi<\chi}A_\xi$.

At every stage of type \textup{(a)} or \textup{(b)} one new free generator is adjoined. Since there are $\chi$ terms of type \textup{(b)}, the resulting group $A$ is free of rank $\chi$. The construction in case \textup{(a)} gives (i). In case \textup{(b)}, the element $g^{-1}f(c)g$ lies either outside $H$ or in some $D_\xi$, and hence outside $A$, proving (ii). The same argument in case \textup{(c)} proves (iii).
\end{proof}

\begin{proposition}\label{prop:automorphism-extension}
Let $\chi>\aleph_0$ and let $H\leq G$ be groups of cardinality $\chi$. Assume $H\leqtr G$ and that $H$ has the $\chi$-free extension property. Let $f\in\Aut(H)$ be non-inner, and let $(B_\nu)_{\nu<\mu}$ be a family of subgroups of $G$, each of cardinality $\chi$, where $\mu\leq\chi$. Then there are a free subgroup $A\leq H$ of rank $\chi$, an element $z$ of infinite order and an extension $G^+=G*_A(A\times\langle z\rangle)$ such that:
\begin{enumerate}[label=\textup{(\roman*)}]
\item $G\leqsm G^+$;
\item every abelian subgroup of $G^+$ is countable, provided the same is true in $G$;
\item $C_{G^+}(f(A))\subseteq H$;
\item for every $\nu<\mu$:
\begin{enumerate}[label=\textup{(\alph*)}]
\item if $B_\nu\leqtr G$, then $B_\nu\leqtr G^+$;
\item if $C_G(B_\nu)\subseteq R_\nu\leq G$, then $C_{G^+}(B_\nu)\subseteq R_\nu$.
\end{enumerate}
\item if $C\subseteq G$ is abelian and non-small in $G$, then $C_{G^+}(C)=C_G(C)$.
\end{enumerate}
\end{proposition}

\begin{proof}
Use Lemma~\ref{lem:separation} to choose $A$ and put $G^+=G*_A(A\times\langle z\rangle)$, where $z$ generates an infinite cyclic group. Statements (i) and (ii) follow from Proposition~\ref{prop:centralizer-extension}(i) and (iv), respectively. By Lemma~\ref{lem:separation}(ii) and Proposition~\ref{prop:centralizer-extension}(ii), we have $C_{G^+}(f(A))=C_G(f(A))\subseteq H$, where the inclusion follows from Lemma~\ref{lem:separation}(i). This proves (iii). By Lemma~\ref{lem:separation}(iii) and Proposition~\ref{prop:centralizer-extension}(ii), every $x\in G^+$ such that $B_\nu^x\leq G$ belongs to $G$. Both assertions in (iv) follow. Finally, (v) follows from Proposition~\ref{prop:centralizer-extension}(iii).
\end{proof}

We next show how to determine an automorphism of $H$ by the images of finitely many subgroups of $H$. These subgroups will then be obtained as centralizers of elements in a suitable overgroup of $H$.

\begin{lemma}\label{lem:rigid-family}
Let $\chi>\aleph_0$ and let $H\leq G$ be groups of cardinality $\chi$, where $H$ has the $\chi$-free extension property. Let $(B_\nu)_{\nu<\mu}$ be a family of subgroups of $G$, each of cardinality $\chi$, with $\mu\leq\chi$. Then there exist five free subgroups $D_1,\ldots,D_5$ of $H$ such that $B_\nu^g\nleq D_i$ for all $\nu<\mu$, $g\in G$ and $i=1,\ldots,5$, and the only automorphism $f$ of $H$ satisfying $f(D_i)=D_i$ for every $i$ is the identity.
\end{lemma}

\begin{proof}
Write $H=\{h_\xi:\xi<\chi\}$. We shall construct elements $x_\xi,y_\xi\in H$ and put $u_\xi=h_\xi x_\xi$, in such a way that the groups $P=\langle x_\xi,y_\xi:\xi<\chi\rangle$ and $Q=\langle u_\xi,y_\xi:\xi<\chi\rangle$ are free on their respective sets of generators and neither contains any of the groups $B_\nu^g$.

Assign the pairs $(\nu,g)\in\mu\times G$ injectively to ordinals less than $\chi$ and put $W_0=\varnothing$. At stage $\xi$, let $P_\xi=\langle x_\eta,y_\eta:\eta<\xi\rangle$ and $Q_\xi=\langle u_\eta,y_\eta:\eta<\xi\rangle$. If a pair $(\nu,g)$ has been assigned to $\xi$, choose $b\in B_\nu$ such that $b^g\notin P_\xi\cup Q_\xi$, which is possible since $|P_\xi\cup Q_\xi|<\chi$, and put $W_{\xi+1}=W_\xi\cup(\{b^g\}\cap H)$. Otherwise put $W_{\xi+1}=W_\xi$. At limit ordinals take unions of the sets $W_\xi$. Let $K_\xi=\langle P_\xi,Q_\xi,h_\xi,W_{\xi+1}\rangle$, so $|K_\xi|<\chi$. Choose $x_\xi$ free over $K_\xi$ and $y_\xi$ free over $\langle K_\xi,x_\xi\rangle$. Hence
$$
\langle K_\xi,x_\xi,y_\xi\rangle=K_\xi*F(x_\xi,y_\xi)=K_\xi*F(u_\xi,y_\xi).
$$
In particular, $P_{\xi+1}=P_\xi*F(x_\xi,y_\xi)$, $Q_{\xi+1}=Q_\xi*F(u_\xi,y_\xi)$, and $P_{\xi+1}\cap K_\xi=P_\xi$, $Q_{\xi+1}\cap K_\xi=Q_\xi$. By induction, $W_\xi\cap(P_\xi\cup Q_\xi)=\varnothing$ for every $\xi<\chi$, and consequently $\bigcup_{\xi<\chi}W_\xi$ is disjoint from $P\cup Q$. It follows that $P$ and $Q$ have the required properties.

Put
\begin{align*}
D_1&=\langle x_\xi:\xi<\chi\rangle, &
D_2&=\langle y_\xi:\xi<\chi\rangle,\\
D_3&=\langle u_\xi:\xi<\chi\rangle, &
D_4&=\langle x_\xi y_\xi:\xi<\chi\rangle,\\
D_5&=\langle [x_\xi,y_\eta]:\xi<\eta<\chi\rangle.
\end{align*}
Each $D_i$ is contained in $P$ or in $Q$, so it is free and contains none of the groups $B_\nu^g$.

Let $f\in\Aut(H)$ be such that $f(D_i)=D_i$ for every $i=1,\ldots,5$. A reduced word in the symbols $(x_\xi y_\xi)^{\pm1}$ remains reduced when expanded in the free generators $x_\xi,y_\xi$ of $P$. If the word contains an inverse symbol, or consists of more than one positive symbol, its expansion contains a letter from $D_2$ followed by one from $D_1$. Therefore the only elements of $D_4$ of the form $ab$, with $1\neq a\in D_1$ and $1\neq b\in D_2$, are the elements $x_\xi y_\xi$. Applying this to $f(x_\xi y_\xi)=f(x_\xi)f(y_\xi)$ and using uniqueness of reduced expressions in $P=D_1*D_2$, we obtain a map $\pi:\chi\to\chi$ such that $f(x_\xi)=x_{\pi(\xi)}$ and $f(y_\xi)=y_{\pi(\xi)}$ for all $\xi<\chi$. Applying the same argument to $f^{-1}$ shows that $\pi$ is a permutation.

If $\alpha\geq\beta$, the homomorphism of $P$ onto $\langle x_\alpha,y_\beta\rangle$ which fixes $x_\alpha,y_\beta$ and sends the remaining free generators to $1$ maps $D_5$ to $1$, but does not map $[x_\alpha,y_\beta]$ to $1$. Thus $[x_\alpha,y_\beta]\in D_5$ if and only if $\alpha<\beta$. Since $f(D_5)=D_5$, the permutation $\pi$ is increasing and hence is the identity. Thus $f$ fixes all $x_\xi$ and $y_\xi$.

Since $f(D_3)=D_3$ and $f(x_\xi)=x_\xi$, we have $f(h_\xi)h_\xi^{-1}=f(u_\xi)u_\xi^{-1}\in D_3$ for every $\xi<\chi$. Hence $f(h)h^{-1}\in D_3$ for every $h\in H$. Applying this also to $y_0h$, and recalling that $f(y_0)=y_0$, we obtain $y_0f(h)h^{-1}y_0^{-1}\in D_3$. As $y_0$ is free over $D_3$, the normal form theorem gives $D_3\cap y_0^{-1}D_3y_0=1$. Therefore $f(h)=h$ for every $h\in H$, and so $f=\operatorname{id}_H$.
\end{proof}

\begin{proposition}\label{prop:rigid-extension}
Let $\chi>\aleph_0$ and let $H\leq G$ be groups of cardinality $\chi$, where $H$ has the $\chi$-free extension property. Let $(B_\nu)_{\nu<\mu}$ be a family of subgroups of $G$, each of cardinality $\chi$, with $\mu\leq\chi$. Then there is a group $E\geq G$ of cardinality $\chi$ containing five elements $z_1,\ldots,z_5$ such that the only automorphism $f$ of $H$ satisfying $f(C_H(z_i))=C_H(z_i)$ for every $i$ is the identity. Moreover:
\begin{enumerate}[label=\textup{(\roman*)}]
\item $G\leqsm E$;
\item every abelian subgroup of $E$ is countable, provided the same is true in $G$;
\item if $C\subseteq G$ is abelian and non-small in $G$, then $C_E(C)=C_G(C)$;
\item if $x\in E$ and $B_\nu^x\leq G$ for some $\nu<\mu$, then $x\in G$.
\end{enumerate}
In particular, if $B_\nu\leqtr G$, then $B_\nu\leqtr E$, and if $C_G(B_\nu)\subseteq R_\nu\leq G$, then $C_E(B_\nu)\subseteq R_\nu$.
\end{proposition}

\begin{proof}
Take the subgroups $D_i$ of $H$ using Lemma~\ref{lem:rigid-family} and put $E_0=G$, $E_i=E_{i-1}*_{D_i}(D_i\times\langle z_i\rangle)$ for $i=1,\ldots,5$, where each $\langle z_i\rangle$ is infinite cyclic. Let $E=E_5$. By the normal form theorem, $C_{E_{i-1}}(z_i)=D_i$ for every $i$, so $C_H(z_i)=D_i$ in $E$ and in every overgroup of $E$, because the centralizer here is taken inside the fixed subgroup $H$. The assertion about automorphisms follows from Lemma~\ref{lem:rigid-family}.

Statements (i) and (ii) follow by repeated application of Proposition~\ref{prop:centralizer-extension}(i) and (iv), respectively. If $C$ is an abelian non-small subset of $G$, then $G\leqsm E_i$ for every $i$, so $C$ is non-small in every $E_i$. Thus Proposition~\ref{prop:centralizer-extension}(iii) gives $C_{E_i}(C)=C_G(C)$ for each $i$, proving (iii). To prove (iv), suppose inductively that every $x\in E_{i-1}$ with $B_\nu^x\leq G$ belongs to $G$. If $B_\nu^x\leq D_i$ for some $x\in E_{i-1}$, then $x\in G$, contrary to the choice of $D_i$. Hence, by Proposition~\ref{prop:centralizer-extension}(ii), every $x\in E_i$ with $B_\nu^x\leq G\leq E_{i-1}$ belongs to $E_{i-1}$, and therefore to $G$. This proves (iv). The two final assertions follow immediately from (iv).
\end{proof}

\section{A criterion for completeness}\label{sec:com}

We shall apply the preceding results to the members of certain continuous chains of groups. The following lemma ensures that the free extension property holds at the stages of cofinality $\chi$.

\begin{lemma}\label{lem:free-extension-chain}
Let $\chi\ge\aleph_0$ be regular, put $\lambda=\chi^+$ and let $(G_\alpha)_{\alpha<\lambda}$ be a continuous increasing chain of groups of cardinality $\chi$. Suppose that for every $\alpha<\lambda$ there is an element $t_\alpha\in G_{\alpha+1}$ of infinite order such that $\langle G_\alpha,t_\alpha\rangle=G_\alpha*\langle t_\alpha\rangle$. If $\gamma<\lambda$ has cofinality $\chi$, then $G_\gamma$ has the $\chi$-free extension property.
\end{lemma}

\begin{proof}
Let $X\subseteq G_\gamma$ with $|X|<\chi$. Since $\cf(\gamma)=\chi$, there is $\beta<\gamma$ with $X\subseteq G_\beta$. For every $\alpha\in[\beta,\gamma)$, the element $t_\alpha$ is free over $G_\alpha$, hence over $\langle X\rangle$. These elements $t_\alpha$ are distinct, and there are $\chi$ of them, since $t_\alpha\notin G_\alpha$ and there are $\chi$ ordinals in $[\beta,\gamma)$.
\end{proof}

\begin{lemma}\label{lem:bk}
Let $\chi\geq\aleph_0$, put $\lambda=\chi^+$, let $\mathcal R$ be a set of cardinality at most $\lambda$, and let $\gamma:\mathcal R\to\lambda$ be a map. Then there exists an injective map $s:\mathcal R\to\lambda$ such that $s(r)>\gamma(r)$ for every $r\in\mathcal R$.
\end{lemma}
\begin{proof}
Write $\mathcal R=\{r_\xi:\xi<\tau\}$, where $\tau\leq\lambda$. Recursively choose distinct ordinals $s(r_\xi)>\gamma(r_\xi)$. At stage $\xi$, fewer than $\lambda$ ordinals have been used, while every tail of $\lambda$ has cardinality $\lambda$.
\end{proof}

In the sequel we shall construct continuous chains $(G_\alpha)_{\alpha<\lambda}$, with $\lambda=\chi^+$, on prescribed increasing continuous families of sets $X_\alpha$, where $|X_\alpha|=|X_{\alpha+1}\setminus X_\alpha|=\chi$. Whenever $G_\alpha$ has underlying set $X_\alpha$ and $H$ is an extension of $G_\alpha$ with $|H\setminus G_\alpha|=\chi$, we identify $H$ with an isomorphic group on $X_{\alpha+1}$ by means of a bijection fixing $X_\alpha$ pointwise.

In both constructions, let $X=\bigcup_{\alpha<\lambda}X_\alpha$ and put $S=S^\lambda_\chi=\{\gamma<\lambda:\cf(\gamma)=\chi\}$. We consider the pairs $(\gamma,\bar w)$ with $\gamma\in S$ and $\bar w\in X^5$. There are at most $\lambda$ such pairs, since $|X|=\lambda$. For each such pair, choose an ordinal $\beta\geq\gamma$ with $\beta<\lambda$ such that all entries of $\bar w$ belong to $X_\beta$. By Lemma~\ref{lem:bk}, we may assign these pairs to distinct stages, with each pair $(\gamma,\bar w)$ assigned to a stage $\alpha>\gamma$ such that all entries of $\bar w$ belong to $X_\alpha$. In the second construction, we shall simultaneously assign systems of equations and inequations to stages.

At each stage $\gamma\in S$, we shall use Proposition~\ref{prop:rigid-extension} to obtain elements $z_{\gamma,1},\ldots,z_{\gamma,5}$ of $G_{\gamma+1}$. At the stage $\alpha$ assigned to a pair $(\gamma,\bar w)$, consider the automorphisms $f$ of $G_\gamma$ satisfying
\begin{equation}\label{eq:tuple-requirement}
f(C_{G_\gamma}(z_{\gamma,i}))=C_{G_\gamma}(w_i)\qquad(i=1,\ldots,5).
\end{equation}
If $f_1$ and $f_2$ both satisfy \eqref{eq:tuple-requirement}, then $f_2^{-1}f_1$ leaves all the subgroups $C_{G_\gamma}(z_{\gamma,i})$ invariant. By Proposition~\ref{prop:rigid-extension}, $f_1=f_2$, so there is at most one such automorphism. If $F$ is an automorphism of the union of the chain which leaves $G_\gamma$ invariant, then $f=F\upharpoonright G_\gamma$ satisfies \eqref{eq:tuple-requirement} for $w_i=F(z_{\gamma,i})$. In particular, its restriction will be considered at the stage assigned to that pair.

\begin{proposition}\label{prop:completeness-criterion}
Let $\chi\ge\aleph_0$ be regular, put $\lambda=\chi^+$ and $S=S^\lambda_\chi=\{\gamma<\lambda:\cf(\gamma)=\chi\}$, and let $(G_\alpha)_{\alpha<\lambda}$ be a continuous increasing chain such that
\begin{enumerate}[label=\textup{(\roman*)}]
\item $|G_\alpha|=\chi$ and $Z(G_\alpha)=1$ for every $\alpha<\lambda$;
\item $G_\beta\leqtr G_\alpha$ whenever $\beta<\alpha<\lambda$;
\item for every $\gamma\in S$ and every non-inner $f\in\Aut(G_\gamma)$ which extends to an automorphism of $G=\bigcup_{\alpha<\lambda}G_\alpha$, there are $A\leq G_\gamma$ and $z\in G\setminus G_\gamma$ such that $[z,A]=1$ and $C_G(f(A))\subseteq G_\gamma$.
\end{enumerate}
Then $G$ is complete.
\end{proposition}

\begin{proof}
Since every $G_\alpha$ has trivial center, so does $G$. By (ii) and the definition of $G$, we have $G_\alpha\leqtr G$ for every $\alpha<\lambda$, and hence $C_G(G_\alpha)=Z(G_\alpha)=1$.

Let $F\in\Aut(G)$ and put $C_F=\{\gamma<\lambda:F(G_\gamma)=G_\gamma\}$. Given $\beta<\lambda$, choose a strictly increasing sequence $(\alpha_\xi)_{\xi<\chi}$ of ordinals greater than $\beta$ such that $F(G_{\alpha_\xi})\cup F^{-1}(G_{\alpha_\xi})\subseteq G_{\alpha_{\xi+1}}$ for every $\xi<\chi$, which is possible since $|G_{\alpha_\xi}|=\chi$ and $\lambda=\chi^+$ is regular. At non-zero limit indices $\xi$, take $\alpha_\xi=(\sup_{\eta<\xi}\alpha_\eta)+1$. Put $\gamma=\sup_{\xi<\chi}\alpha_\xi$. Then $\beta<\gamma<\lambda$ and $\cf(\gamma)=\chi$, since $\chi$ is regular. By continuity, $G_\gamma=\bigcup_{\xi<\chi}G_{\alpha_\xi}$, so our choice of the $\alpha_\xi$ gives $F(G_\gamma)\subseteq G_\gamma$ and $F^{-1}(G_\gamma)\subseteq G_\gamma$. Hence $F(G_\gamma)=G_\gamma$. Thus $C_F\cap S$ is cofinal in $\lambda$.

If $\gamma\in C_F\cap S$ and $f=F\upharpoonright G_\gamma$ is non-inner, choose $A$ and $z$ as in (iii). Since $z$ centralizes $A$, the element $F(z)$ belongs to $C_G(f(A))\subseteq G_\gamma$. But $z\notin G_\gamma$ and $F(G_\gamma)=G_\gamma$, a contradiction. Hence $F\upharpoonright G_\gamma$ is inner for every $\gamma\in C_F\cap S$.

For each $\gamma\in C_F\cap S$, choose $g_\gamma\in G_\gamma$ such that $F(a)=g_\gamma^{-1}ag_\gamma$ for all $a\in G_\gamma$. If $\gamma<\delta$ belong to $C_F\cap S$, then $g_\delta g_\gamma^{-1}\in C_G(G_\gamma)=1$. Thus all the elements $g_\gamma$ are equal, and, as $C_F\cap S$ is cofinal in $\lambda$, a single element induces $F$ on all of $G$. Therefore $G$ is complete.
\end{proof}

\section{Proof of Theorem~\ref{thm:shelah-type}}

Let $\kappa>\aleph_0$ be a regular cardinal and put $\lambda=\kappa^+$. Apply Lemma~\ref{lem:ec-extension} to $F_\kappa$, with empty families, to obtain an existentially closed group $M_0$ of cardinality $\kappa$ all of whose abelian subgroups are countable. If $2^{\aleph_0}\leq\lambda$, choose a family $(L_\alpha)_{\alpha<\lambda}$ of finitely generated groups containing a representative of every isomorphism type of finitely generated group. Such a family exists because each finitely generated group is a quotient of a free group of finite rank, so there are at most $2^{\aleph_0}$ such types. Otherwise, take $L_\alpha=1$ for every $\alpha<\lambda$.

Let
$$
S=S^\lambda_\kappa=\{\gamma<\lambda:\cf(\gamma)=\kappa\},
\qquad
X_\alpha=\kappa\times(1+\alpha)
\quad(\alpha<\lambda).
$$
The family $(X_\alpha)_{\alpha<\lambda}$ is increasing and continuous, $|X_\alpha|=\kappa$, and $|X_{\alpha+1}\setminus X_\alpha|=\kappa$. We may assume that the underlying set of $M_0$ is $X_0$.

Assign the pairs $(\gamma,\bar w)$, with $\gamma\in S$ and $\bar w\in X^5$, to stages as above, where $X=\bigcup_{\alpha<\lambda}X_\alpha$.

We construct a continuous increasing chain $(M_\alpha)_{\alpha<\lambda}$, where each $M_\alpha$ has underlying set $X_\alpha$, together with an increasing family of sets $\mathcal Q_\alpha$ of quadruples, starting with $\mathcal Q_0=\varnothing$, such that the following conditions hold:
\begin{enumerate}[label=\textup{(I\arabic*)}]
\item $M_\alpha$ is existentially closed and $|M_\alpha|=\kappa$;
\item every abelian subgroup of $M_\alpha$ is countable;
\item $M_\beta\leqsm M_\alpha$ whenever $\beta<\alpha$;
\item $M_\beta\leqtr M_\alpha$ whenever $\beta<\alpha$;
\item $C_{M_\alpha}(f(A))\subseteq M_\gamma$ for every $(\gamma,f,A,z)\in\mathcal Q_\alpha$;
\item for every $\beta<\alpha$, there is an element $t_\beta\in M_{\beta+1}$ free over $M_\beta$;
\item if $\beta<\alpha$ and $C\subseteq M_\beta$ is abelian and non-small in $M_\beta$, then $C_{M_\alpha}(C)\subseteq M_\beta$.
\end{enumerate}

Suppose that $M_\alpha$ and $\mathcal Q_\alpha$ have been constructed and put $G=M_\alpha$ and $\mathcal Q_{\alpha+1}=\mathcal Q_\alpha$. Let $\mathcal H_\alpha=\{M_\beta:\beta\leq\alpha\}$ and let $\mathcal B_\alpha$ be the family of subgroups $f(A)$ indexed by the quadruples $(\gamma,f,A,z)\in\mathcal Q_\alpha$. Both families have cardinality at most $\kappa$, and all their members have cardinality~$\kappa$.

If $\alpha\in S$, then $M_\alpha$ has the $\kappa$-free extension property by Lemma~\ref{lem:free-extension-chain}. Apply Proposition~\ref{prop:rigid-extension} with $H=G=M_\alpha$ and the family $\mathcal H_\alpha\cup\mathcal B_\alpha$. Replace $G$ by the resulting extension and denote by $z_{\alpha,1},\ldots,z_{\alpha,5}$ the five elements given by the proposition.

If a pair $(\gamma,\bar w)$ has been assigned to $\alpha$ and there exists a non-inner automorphism $f$ of $M_\gamma$ satisfying \eqref{eq:tuple-requirement}, apply Proposition~\ref{prop:automorphism-extension} with $H=M_\gamma$ and the family $\mathcal H_\alpha\cup\mathcal B_\alpha$. This is possible since $M_\gamma$ has the $\kappa$-free extension property by Lemma~\ref{lem:free-extension-chain}. We obtain a free subgroup $A\leq M_\gamma$ of rank $\kappa$ and an extension $G^+=G*_A(A\times\langle z\rangle)$ such that $C_{G^+}(f(A))\subseteq M_\gamma$. Replace $G$ by $G^+$, add $f(A)$ to $\mathcal B_\alpha$, and put $\mathcal Q_{\alpha+1}=\mathcal Q_\alpha\cup\{(\gamma,f,A,z)\}$.

By Propositions~\ref{prop:rigid-extension} and \ref{prop:automorphism-extension}, every abelian subgroup of $G$ is countable, $M_\beta\leqtr G$ for every $\beta\leq\alpha$, and $C_G(f(A))\subseteq M_\gamma$ for every $(\gamma,f,A,z)\in\mathcal Q_{\alpha+1}$. Moreover, $M_\alpha\leqsm G$, and the centralizers of abelian non-small subsets of $M_\alpha$ are unchanged. By (I3) and (I7), it follows that $C_G(C)\subseteq M_\beta$ whenever $\beta\leq\alpha$ and $C$ is an abelian non-small subset of $M_\beta$.

Replace $G$ by $G*L_\alpha$. By Proposition~\ref{prop:finite-amalgam}, with trivial amalgamated subgroup, $M_\alpha\leqsm G$ still holds, all abelian subgroups of $G$ remain countable, and all the transporter and centralizer conditions just established are preserved.

Apply Lemma~\ref{lem:ec-extension} to $G$ with the families $\mathcal H_\alpha$ and $\mathcal B_\alpha$, taking $R_j=M_\gamma$ for each member $B_j=f(A)$ indexed by $(\gamma,f,A,z)\in\mathcal Q_{\alpha+1}$. Let $M_{\alpha+1}$ be the resulting group, which we may identify with a group on $X_{\alpha+1}$ by means of a bijection fixing $M_\alpha$ pointwise. Since $M_{\alpha+1}$ contains a free product $G*F$, with $F$ free of rank $\kappa$, we may choose an element $t_\alpha$ free over $G$ and hence over $M_\alpha$. In particular, if $C$ is abelian and non-small in $M_\beta$, for $\beta\leq\alpha$, it remains non-small in $G$ by (I3) and transitivity of $\leqsm$. Lemma~\ref{lem:ec-extension}(v) then gives $C_{M_{\alpha+1}}(C)=C_G(C)\subseteq M_\beta$, proving (I7). The remaining conditions follow from the other assertions of the lemma and the preceding construction.

If $\delta<\lambda$ is a limit ordinal, set $M_\delta=\bigcup_{\alpha<\delta}M_\alpha$ and $\mathcal Q_\delta=\bigcup_{\alpha<\delta}\mathcal Q_\alpha$. Since $|\delta|\leq\kappa$, we have $|M_\delta|=\kappa$. Every finite system of equations and inequations with coefficients in $M_\delta$ has all its coefficients in some $M_\alpha$, with $\alpha<\delta$. Thus $M_\delta$ is existentially closed. Conditions (I3), (I4), (I6) and (I7) follow by taking unions. Since every quadruple in $\mathcal Q_\delta$ belongs to some $\mathcal Q_\alpha$ with $\alpha<\delta$, condition (I5) also follows by taking unions. Finally, by (I2), (I7) and Lemma~\ref{lem:limit-abelian}, every abelian subgroup of $M_\delta$ is countable.

Let $M=\bigcup_{\alpha<\lambda}M_\alpha$. Since the underlying set of $M$ is $X$, we have $|M|=\lambda$. As at the limit stages, $M$ is existentially closed and every abelian subgroup of $M$ is countable.

We now apply Proposition~\ref{prop:completeness-criterion}. Each $M_\alpha$ has trivial center by (I1), and $M_\beta\leqtr M_\alpha$ whenever $\beta<\alpha<\lambda$ by (I4). Let $\gamma\in S$ and let $f$ be a non-inner automorphism of $M_\gamma$ which extends to an automorphism $F$ of $M$. Put $w_i=F(z_{\gamma,i})$ for $i=1,\ldots,5$. Then $f$ is the unique automorphism of $M_\gamma$ satisfying \eqref{eq:tuple-requirement}. Let $\alpha$ be the stage assigned to $(\gamma,\bar w)$. By construction, there is a quadruple $(\gamma,f,A,z)\in\mathcal Q_{\alpha+1}$ with $z\notin M_\gamma$ and $[z,A]=1$. Since the family $(\mathcal Q_\beta)_{\beta<\lambda}$ is increasing, (I5) gives $C_M(f(A))\subseteq M_\gamma$. Hence all hypotheses of Proposition~\ref{prop:completeness-criterion} are satisfied, and $M$ is complete.

Finally, for every $\alpha<\lambda$, a copy of $L_\alpha$ is contained in $M_{\alpha+1}$. Hence if $2^{\aleph_0}\leq\lambda$, the group $M$ contains a copy of every finitely generated group.\hfill\qedsymbol

\section{Proof of Theorem~\ref{thm:kappa-ec-complete}}\label{sec:kappa-ec-construction}

The necessity of $\lambda^{<\kappa}=\lambda$ follows from Proposition~\ref{prop:necessity}.

Conversely, let $\kappa>\aleph_0$ be a cardinal and let $\theta\geq\kappa$ be regular. Put $\lambda=\theta^+$ and assume $\lambda^{<\kappa}=\lambda$. For each $\alpha<\lambda$, put $X_\alpha=\theta\times(1+\alpha)$, and let $X=\bigcup_{\alpha<\lambda}X_\alpha$ and $S=S^\lambda_\theta=\{\gamma<\lambda:\cf(\gamma)=\theta\}$. Let $\mathcal E$ be the set of all systems of fewer than $\kappa$ equations and inequations with coefficients in $X$ and variables from a fixed set of cardinality $\kappa$. Since $\lambda^{<\kappa}=\lambda$, we have $|\mathcal E|\leq\lambda$. The coefficients of each system belong to some $X_\alpha$, since there are fewer than $\kappa$ of them and $\lambda$ is regular. By Lemma~\ref{lem:bk}, we assign the systems $\Sigma\in\mathcal E$ and the pairs $(\gamma,\bar w)\in S\times X^5$ to distinct stages $\alpha<\lambda$, so that the coefficients of $\Sigma$ belong to $X_\alpha$ for each system, and $\alpha>\gamma$ and $\bar w\in X_\alpha^5$ for each pair. By replacing each assigned stage $\alpha$ with $\alpha+1$, we may assume that all assigned stages are successor ordinals and hence lie outside $S$.

Let $N_0$ be a free group of rank $\theta$ with underlying set $X_0$. We construct a continuous increasing chain $(N_\alpha)_{\alpha<\lambda}$ with underlying sets $X_\alpha$, together with an increasing family of sets $\mathcal Q_\alpha$ of quadruples, starting with $\mathcal Q_0=\varnothing$, such that:
\begin{enumerate}[label=\textup{(J\arabic*)}]
\item $|N_\alpha|=\theta$ and $Z(N_\alpha)=1$;
\item $N_\beta\leqtr N_\alpha$ whenever $\beta<\alpha$;
\item $C_{N_\alpha}(f(A))\subseteq N_\gamma$ for every $(\gamma,f,A,z)\in\mathcal Q_\alpha$;
\item for every $\beta<\alpha$, there is an element $t_\beta\in N_{\beta+1}$ free over $N_\beta$;
\item every abelian subgroup of $N_\alpha$ has cardinality at most $\kappa$;
\item if $\beta<\alpha$ and $C\subseteq N_\beta$ is an abelian subset of cardinality $\kappa$, then $C_{N_\alpha}(C)\subseteq N_\beta$.
\end{enumerate}

Suppose that $N_\alpha$ and $\mathcal Q_\alpha$ have been constructed. Let
$$
\mathcal F_\alpha=\{N_\beta:\beta\leq\alpha\}
\cup\{f(A):(\gamma,f,A,z)\in\mathcal Q_\alpha\}.
$$
The family $\mathcal F_\alpha$ has at most $\theta$ members, each of cardinality $\theta$. Put $\mathcal Q_{\alpha+1}=\mathcal Q_\alpha$.

For every $\gamma\in S$ with $\gamma\leq\alpha$, the group $N_\gamma$ has the $\theta$-free extension property by (J4) and Lemma~\ref{lem:free-extension-chain}.

If $\alpha\in S$, apply Proposition~\ref{prop:rigid-extension} to $H=G=N_\alpha$ and the family $\mathcal F_\alpha$ to obtain an extension $P$ and five elements $z_{\alpha,1},\ldots,z_{\alpha,5}$.

If a system $\Sigma\in\mathcal E$ has been assigned to $\alpha$ and has a solution $\bar b$ in an overgroup $U$ of $N_\alpha$, let $K$ be generated by its coefficients and put $L=\langle K,\bar b\rangle\leq U$. Set $P=N_\alpha*_K L$, so that $\Sigma$ has a solution in $P$. Note that $|K|,|L|<\kappa\leq\theta$, since the system involves fewer than $\kappa$ coefficients and variables and $\kappa$ is uncountable.

If a pair $(\gamma,\bar w)$ has been assigned to $\alpha$ and there exists a non-inner automorphism $f$ of $N_\gamma$ satisfying \eqref{eq:tuple-requirement}, apply Proposition~\ref{prop:automorphism-extension} to $H=N_\gamma$, $G=N_\alpha$ and the family $\mathcal F_\alpha$. We obtain an extension $P=N_\alpha*_A(A\times\langle z\rangle)$ such that $C_P(f(A))\subseteq N_\gamma$. Put $\mathcal Q_{\alpha+1}=\mathcal Q_\alpha\cup\{(\gamma,f,A,z)\}$.

In all other cases put $P=N_\alpha$.

Propositions~\ref{prop:small-amalgam}, \ref{prop:automorphism-extension} and \ref{prop:rigid-extension} give $|P|=\theta$, $N_\beta\leqtr P$ for every $\beta\leq\alpha$, and $C_P(f(A))\subseteq N_\gamma$ for every $(\gamma,f,A,z)\in\mathcal Q_{\alpha+1}$.

Set $N_{\alpha+1}=P*\langle t_\alpha\rangle$, where $\langle t_\alpha\rangle$ is infinite cyclic. By Proposition~\ref{prop:small-amalgam}, conditions (J2) and (J3) are preserved, while (J1) and (J4) follow from the properties of free products, since $P$ is non-trivial. Since $|N_{\alpha+1}\setminus N_\alpha|=\theta$, we may identify $N_{\alpha+1}$ with a group on $X_{\alpha+1}$ as before.

To verify (J5) and (J6) at successor stages, observe that each step from $N_\alpha$ to $N_{\alpha+1}$ is an amalgamated product over a subgroup of cardinality less than $\kappa$, with the new factor of cardinality at most $\kappa$, or a centralizer extension over a free subgroup. In either case, Lemma~\ref{lem:abelian-amalgam} (with $\tau=\kappa$) shows that abelian subgroups still have cardinality at most $\kappa$, and in the latter case, the new factor is a direct product of a free group and an infinite cyclic group, so its abelian subgroups are countable. Moreover, by Lemma~\ref{lem:first-edge}, no new element can centralize an abelian subset of the preceding group of cardinality $\kappa$, because such a subset cannot be contained in a conjugate of the amalgamated subgroup, which either has cardinality less than $\kappa$ or is free. Thus, if $\beta\leq\alpha$ and $C\subseteq N_\beta$ is an abelian subset of cardinality $\kappa$, then $C_{N_{\alpha+1}}(C)=C_{N_\alpha}(C)$, and this is contained in $N_\beta$ by (J6) for $N_\alpha$ if $\beta<\alpha$, and trivially if $\beta=\alpha$. This proves (J6) for $N_{\alpha+1}$.

If $\delta<\lambda$ is a limit ordinal, set $N_\delta=\bigcup_{\alpha<\delta}N_\alpha$ and $\mathcal Q_\delta=\bigcup_{\alpha<\delta}\mathcal Q_\alpha$. Conditions (J1)--(J4) and (J6) are preserved under these unions. For (J5), let $D$ be an abelian subgroup of $N_\delta$. If $\cf(\delta)\leq\kappa$, then $D$ is the union of at most $\kappa$ subgroups, each of cardinality at most $\kappa$, so $|D|\leq\kappa$. If $\cf(\delta)>\kappa$ and $|D|>\kappa$, choose a subset $C\subseteq D$ of cardinality $\kappa$. There is $\beta<\delta$ with $C\subseteq N_\beta$. By (J6), $D\subseteq C_{N_\delta}(C)\subseteq N_\beta$, contrary to (J5). This proves (J5).

Let $N=\bigcup_{\alpha<\lambda}N_\alpha$. Since its underlying set is $X$, we have $|N|=\lambda$. Every system of fewer than $\kappa$ equations and inequations with coefficients in $N$ belongs, up to renaming its variables, to $\mathcal E$. If such a system is solvable in an overgroup of $N$, it is also solvable in an overgroup of $N_\alpha$ at its assigned stage $\alpha$, and hence has a solution in $N_{\alpha+1}$. Thus $N$ is $\kappa$-existentially closed. The same argument as at limit stages shows that every abelian subgroup of $N$ has cardinality at most $\kappa$. If $D$ is an abelian subgroup with $|D|<\kappa$, the system $\{[x,d]=1,\ x\neq d:d\in D\}$ has fewer than $\kappa$ equations and inequations and is solvable in $N\times\mathbb Z$. Hence it has a solution in $N$, so $D$ is properly contained in an abelian subgroup of $N$. Consequently every maximal abelian subgroup of $N$ has cardinality $\kappa$, which is the smallest possible cardinality in a $\kappa$-existentially closed group.

Finally, if $\gamma\in S$ and a non-inner automorphism $f$ of $N_\gamma$ extends to an automorphism $F$ of $N$, then $f$ satisfies \eqref{eq:tuple-requirement} for $w_i=F(z_{\gamma,i})$, $i=1,\ldots,5$. At the stage $\alpha$ assigned to $(\gamma,\bar w)$, we obtain a quadruple $(\gamma,f,A,z)\in\mathcal Q_{\alpha+1}$ with $z\notin N_\gamma$ and $[z,A]=1$. By (J3), $C_N(f(A))\subseteq N_\gamma$. Hence Proposition~\ref{prop:completeness-criterion} gives that $N$ is complete. \hfill\qedsymbol

\bigskip

\section*{AI assistance in the development of this work}

The development of this paper started from some of my (human-generated) notes and grew to involve extensive interaction with several versions of OpenAI's ChatGPT, whose contributions went beyond proof checking and manuscript preparation. I describe here how this interaction shaped the mathematical content of the paper.

My work on Question~20.40 of the Kourovka Notebook began with a detailed study of the papers of Shelah \cite{Shelah1977} and Hickin \cite{Hickin1985}. Taking inspiration from their ideas and from ideas that emerged during the preparation of \cite{BresciaErsoyKuzucuoglu2025}, I developed a construction that appeared to give complete counterexamples at successor cardinals $\kappa^+$ under the additional set-theoretic assumption $2^\kappa=\kappa^+$. Almost all of the present separation mechanism of Section~\ref{sec:sep} and the completeness criterion of Section~\ref{sec:com} were already part of this construction, which relied on centralizers and HNN extensions, on the relation $\leqtr$, and on Shelah's notion of smallness.

When GPT-5.6 became available to me, I submitted my research notes to it for a critical examination. The model helped identify and resolve gaps in my arguments and substantially simplify the proofs. In particular, a more systematic use of Bass–Serre theory allowed us to eliminate most of the technical machinery I had taken from Hickin and with several lengthy computations. At that stage, however, the cardinal-arithmetic assumption remained essential to the construction. Despite extensive efforts with GPT-5.6 and, subsequently, GPT-6, we were unable to remove it.

The decisive step came with GPT-6.2. In response to my very first prompt addressing this obstacle, the model proposed a combinatorial argument that was already close to what is now Lemma \ref{lem:rigid-family}. Its original construction involved seven free subgroups, which we subsequently managed to reduce to five. This idea made it possible to replace the enumeration of automorphisms by that of finite tuples of elements, hence removing the assumption $2^\kappa=\kappa^+$. This represents a central mathematical contribution of ChatGPT to the present work.

The paper thus resulted from an interaction between my own mathematical research and these models, whose contributions ranged from language editing and the correction and simplification of proofs to the development of a key new mathematical argument. I have personally checked all the arguments in the final manuscript, whether human- or AI-generated, and take full responsibility for its mathematical content.

After the first version of this paper was completed, all its numbered results were formalized in Lean~4 \cite{BresciaLean}. The code was written entirely by Claude Opus 5.6, on my instructions. Since the proofs are verified by the kernel of Lean, only the definitions and the statements have to be compared with those of the paper, and I have checked that they agree. The formal proofs do not always follow the ones given here: for instance, Lemmas~\ref{lem:first-edge} and~\ref{lem:abelian-amalgam} are proved there by means of normal forms, without using Bass--Serre theory, which is currently missing in Mathlib. The formalization also showed that the regularity of $\chi$ is not needed in the results of Section~\ref{sec:sep}, which are now stated without it.

\end{document}